\documentclass[11pt]{amsart}
\usepackage{amsmath,amsthm, amscd, amssymb, amsfonts, mathtools,color}

\usepackage[nobysame]{amsrefs}
\usepackage[all]{xy}
\usepackage{mathrsfs}
\usepackage{enumitem}
\usepackage[T2A,T1]{fontenc}
\usepackage{rotating}
\usepackage{multicol}

\usepackage{hyperref}

\allowdisplaybreaks

 \hypersetup{colorlinks=true,citecolor=cyan,linkcolor=blue,linktocpage=true}

\usepackage[ansinew]{inputenc}
\usepackage{graphicx,fancyhdr}

\newcommand{\trid}{\triangleright}
\newcommand{\fiz}{\triangleleft}

\numberwithin{equation}{section}
\newtheorem{theorem}{Theorem}[section]
\newtheorem{lemma}[theorem]{Lemma}
\newtheorem{coro}[theorem]{Corollary}

\newtheorem{prop}[theorem]{Proposition}
\newtheorem{claim}{Claim}

\theoremstyle{definition}
\newtheorem{definition}[theorem]{Definition}
\newtheorem{example}[theorem]{Example}

\theoremstyle{remark}
\newtheorem{remark}[theorem]{Remark}

\newcommand{\pf}{\begin{proof}}
\newcommand{\epf}{\end{proof}}

\newcounter{tabla}\stepcounter{tabla}

\begin{document}

\title[Exact factorization]
{Exact factorizations of groups}

\author[Kochloukova]{Dessislava H. Kochloukova}
\address
{Department of Mathematics, State University of Campinas (UNICAMP), 13083-859, Campinas, SP, Brazil}
\email{desi@unicamp.br}

\begin{abstract} We study exact factorizations of groups and create new examples where the factor groups are metabelian groups that are not wreath products.  We use virtual endomorphisms to study exact factorizations. We observe how recent work on tdlc groups imply that polycyclic groups  cannot be generated by a bi-reversible automaton.
\end{abstract} 
\maketitle

\setcounter{tocdepth}{1}
\tableofcontents

\section*{Introduction}

Any matched pair of groups $(M, L, \trid, \fiz)$ corresponds to an exact factorization $M \bowtie L$.
Exact factorizations of groups are discussed in many papers and could be found under different names as Zappa-Szep product or bicrossproduct group. A group $G$ is an exact factorization $G_1 \bowtie G_2$ if $G_1$ and $G_2$ are subgroups of $G$ with trivial intersection and $G = G_1 G_2$. 

 In this paper we are interested in  the following question: for a fixed group $G_1$ we want to find a group $G_2$ and an exact factorization $G_1 \bowtie G_2$ with mutually faithful actions. 
The first exact factorization of infinite, finitely generated, non-soluble discrete groups 
we are aware of appears in the PhD thesis of Wise \cite{Wise} 
who uses geometric methods to study special 2-complexes,whose fundamental group 
has the property that its universal cover is the direct product of two trees. 
By construction these groups are cocompact lattices 
$\Lambda$ in a product $Aut(T_{2m}) \times Aut(T_{2n})$
of automorphism groups of regular trees. 
Soon after in \cite{Burger-Mozes}
Burger and Mozes used such groups to construct the first examples of finitely presented,
torsion-free simple groups. 
We discuss the class of groups associated to 2-complexes in section \ref{BMWgroups}, 
where we called them Burger-Mozes-Wise groups, some authors called them fundamental groups 
of square complexes. The amazing property that the Burger-Mozes-Wise groups have is that 
they have an exact factorization of two free groups of finite rank, i.e., $F_X \bowtie F_Y$.
We use this as a starting point to characterize matched pairs of groups of finite type 
in section \ref{pairsvsautomata}, where we reduce 
exact factorizations to the study of groups generated by bi-reversible automata. 
The link between automata theory and fundamental group of square complexes was discovered by 
Glasner and Mozes in \cite{G-M}.

A finite (Mealy) automaton $A = (S, X, r)$ contains a finite set of states $S$, 
a finite set of letters $X$ and a map $r : S \times X \to X \times S$. 
Iterating use of $r$ permits one to view the elements of $S$ as "acting" 
on the left of the free monoid $X^*$ that can be thought of as a regular tree. 
Similarly if we view $X$ "acting" on the right of $S^*$ and this "describes" 
the dual automaton $\partial A$. The formal definition of the dual automaton 
$\partial A$ is slightly different since in our definition of automaton 
states act on the left, but every right action becomes a left one at 
the expense of considering an anti-homomorphism of the relevant structure. 
From now on whenever we use the word automaton we mean Mealy automaton.

Many interesting and important groups as the Grigorchuk group \cite{Gri}, the Gupta-Sidki
group \cite{Gu-Si} are generated by a finite automaton but in both cases such an automaton 
is not bi-reversible. As pointed out by Bondarenko-Kivva in \cite{Bo-Ki} 
the defining relations of the bi-reversible automaton $A$ can be used to 
define an exact factorization $ G_{\partial A}^{op}\bowtie G_A$.
We say that a matched pair of groups $(M, L, \trid, \fiz)$ is of finite type if both $M$ and $L$ are finitely generated and each one acts on the other with finite orbits.

 \begin{prop} \label{Prop0.1} Let $(M, L, \trid, \fiz)$ be a matched pair of groups of finite orbit type 
 with $M \not= 1 \not= L$. Then
\begin{enumerate}[leftmargin=*,label=\rm{(\alph*)}]
\item there is a matched pair of groups $(F_X, F_S, \trid, \fiz)$, with both $F_X$ and ${F}_S$ finitely generated free groups such that $(M, L, \trid, \fiz)$ is a quotient of 
\[(F_X, {F}_S, \trid, \fiz).\]

\item there is a finite bi-reversible automaton $A$ uniquely determined by the matched pair of groups $(F_X, {F}_S, \trid, \fiz)$ such that $(G_{\partial A}^{op}, G_{ A}, \trid, \fiz)$ is a quotient of $(M, L, \trid, \fiz)$.

\item If $(M_0, L_0, \trid, \fiz)$ is a matched pair of groups with $M_0 \not= 1 \not= L_0$, 
and it is a quotient of $(M, L, \trid, \fiz)$, then there is a quotient automaton $A_0$ of $A$ such that $(G_{ \partial A_0}^{op}, G_{A_0}, \trid, \fiz)$ is a quotient of $(M_0, L_0, \trid, \fiz)$

\item In the matched pair of groups $(G_{\partial A}^{op}, G_{ A}, \trid, \fiz)$ the group $G_A$ acts faithfully on $G_{\partial A}^{op}$ and the group $G_{\partial A}^{op}$ acts faithfully on $G_A$.
\end{enumerate}

\end{prop}

Research in automata theory is primary concern with automata that create infinite groups 
and unfortunately there are very few examples of finitely generated discrete groups 
generated by bi-reversible finite automata and nothing for infinite automata. 
We discuss in details the known examples in section \ref{bi-reversibleexample}. 
The case when $G_A$ is a generalized lamplighter groups was considered by various authors Bondarenko, D'Angeli and Rodaro in \cite{B-DA-R}, Elsayed and Savchuk in \cite{A-Sav}, 
Skipper and Steinberg in \cite{Ski-Ste} with the most general case of restricted wreath product 
$N \wr \mathbb{Z}$ for an arbitrary finite abelian group $N$ considered by 
Francoeur in \cite{Fran}. 
Another case that was studied by Burger and Mozes, Savchuk and Vorobets, Vorobets and Vorobetsin 
\cite{Burger-Mozes}, \cite{S-V}, \cite{Vo-Vo} is when $G_A$ is a free group of finite rank or 
a free product of finite cyclic groups. In this paper we give an example done by hand of $G = G_1 \bowtie G_2$ 
where both groups $G_1$ and $G_2$ are isomorphic to the wreath product
$\mathbb{F}_p \wr \mathbb{Z}$ and mutual actions are faithful, see section \ref{newexample}. 
We point out in remark \ref{generalFran} how this example extends to 
the wreath product $M \wr \mathbb{Z}$ for $M$ a finite abelian group of odd order 
and this gives a different realization of $M \wr \mathbb{Z}$ as 
the group of bi-reversible automaton than the one constructed in \cite{Fran}. 
We do not construct explicitly the automaton but point that the dual group 
is isomorphic to $M \wr \mathbb{Z}$. With the same method we construct the 
following exact factorization that gives as new metabelian group $G_1$ 
generated by bi-reversible automata. We explain in remark \ref{example-meta3} 
how this generalizes.

\begin{theorem}
There is a metabelian group $G = G_1 \bowtie G_2$ where 
$G_1 \simeq (\mathbb{F}_p [x_1^{\pm 1}, x_2^{\pm 1}]/ (3 x_1 - 2 x_2 -1) ) \rtimes Q_1$, 
where $Q_1 = \langle x_1, x_2 \rangle \simeq \mathbb{Z}^2$ and 
$G_2 \simeq \mathbb{F}_p \wr \mathbb{Z}$, $p > 3$ is a prime. Furthermore 

a) the mutual actions of $G_1$ and $G_2$ are faithful,

b) $G_1$ acts on $G_2$ with finite orbits and $G_2$ acts on $G_1$ with finite orbits.
\end{theorem}

It is worth mentioning that being generated by a bi-reversible automaton is very restrictive. 
Klimann showed in \cite{Klim} that if a group generated by a bi-reversible 
(Mealy) automaton contains an element of infinite order, then it must have 
exponential growth and this was later generalized by Francoeur and Mitrofanov 
in \cite{Fran-Mi} for the semigroup of reversible (Mealy) automaton. 
Thus a finitely generated nilpotent group cannot be generated by finite 
bi-reversible automaton.

\begin{prop}An infinite polycyclic group cannot be generated by 
finite bi-reversible automaton, i.e., there is not an exact factorization 
$M \bowtie L$ with $M$ and $L$ finitely generated, acting faithfully 
and with finite orbits on each other and one of the groups is polycyclic.
\end{prop}

The above theorem follows from some recent results that link groups generated 
by finite bi-reversible automaton and uniform lattices in totally disconnected 
locally compact groups \cite{Fran-preprint}, \cite{Boud}, \cite{Ma-Sh-St-Wo}.

In section \ref{virt-endo-sec} we modify the technique of virtual endomorphisms 
in order to be able to get not only a self-similar group but one that is a factor 
of an exact factorization. A virtual endomorphisms associated to transitive 
self-similar groups were studied by Nekrashevich \cite{Nekrash} and 
Nekrashevich and Sidki in \cite{Ne-Si}. 
A virtual endomorphism $f : H \to G$ is a group homomorphism where 
$H$ is a subgroup of finite index in $G$. 
It is simple if there is no normal subgroup of $G$ that is inside 
$H$ and $f$-invariant. 
The non-transitive case was studied in \cite{Da-Sa-Si}, 
by considering a finite set ${\mathcal F} = \{f_1, \ldots, f_s \}$ 
of virtual endomorphisms $f_k : H_k \to G$. The set ${\mathcal F}$ 
of virtual endomorphisms of $G$ is simple if there is no non-trivial 
normal subgroup $K$ of $G$ that is $f_k$-invariant for every $1 \leq k \leq s$. 
In the original approach in \cite{Da-Sa-Si}, \cite{Ne-Si},  \cite{Nekrash}
the virtual endomorphisms considered are not required to be injective and the self-similar groups 
constructed are never generated by bi-reversible automaton. 
As we want to construct exact factorization of groups, i.e., self-similar groups that 
are part of exact factorizations, we will need more specific virtual endomorphisms 
and the original construction has to to modified.
A virtual endomorphism $f_k$ is called {\it special} if it is injective 
and $[G : H_k] = [G : Im (f_k)]$.

\begin{prop}Let $F_X$ denote the free group with a free basis $X$. 
Any exact factorization of groups  $F_X \bowtie G$ where $G$ acts with finite orbits 
on $F_X$ is induced by a set of special virtual endomorphisms 
${\mathcal F}=\{f_1, \ldots, f_s\}$ where $f_k : H_k \to G$ for $ 1 \leq k \leq s$ 
and every set of special virtual endomorphisms ${\mathcal F}$ induces an 
exact factorization   $F_X \bowtie G$, for some finite set $X$. 
Furthermore $G$ acts faithfully on $F_X$ if $ {\mathcal F} $ is a 
simple set of virtual endomorphisms. 
\end{prop}
Then by Proposition \ref{Prop0.1} we obtain: 

\begin{coro} Any exact factorization $L \bowtie G$ of groups where $G$ acts with finite orbits on $L$ is induced by a set of special virtual endomorphisms ${\mathcal F}=\{f_1, \ldots, f_s\}$ where $f_k : H_k \to G$ for $ 1 \leq k \leq s$ and every set of special virtual endomorphisms ${\mathcal F}$ induces an exact factorization  $L \bowtie G$. Furthermore $G$ acts faithfully on $L$ if $ {\mathcal F} $ is a simple set of virtual endomorphisms.
\end{coro}

This paper  contains results  that are  part of a bigger paper that has been in progress since august 2025. I decided to put the current version on arxiv  after discovering the preprint \cite{Ate} that developed independently and using AI a partial case (transitive action) of the above proposition. 

\medskip

{\bf Acknowledgments}  D. K. is partially supported by bolsa de produtividade em pesquisa CNPq 301222/2026-6 and FAPESP 2024/14914-9. 

{\bf AI disclosure} AI was not used in the preparation of this paper.

\section{Exact factorizations and matched pairs} \label{subsec:exact-fact}

\

An \emph{exact factorization} of a group $G$ consists of a pair $(M,L)$ 
of subgroups of $G$ such that the restriction of the multiplication map 
$M \times L \to G$
is bijective. That is, given $g \in G$, there exist unique
$m \in M$ and $\ell \in L$ such that $g = m\ell$, or equivalently $G = ML$ and the intersection $M\cap L$ is the trivial subgroup.

Exact factorizations are in a bijective correspondence with matched pairs.

\begin{definition}\label{def:matched-pair}
	A \emph{matched pair} of groups is a collection $(M, L, \trid, \fiz)$ where $M$ and $L$ are groups,
	\begin{align*}
		\xymatrix{ L& L \times M \ar@{->}[r]^{ \quad\trid } 
			\ar@{->}[l]_{ \fiz \quad}&M}
	\end{align*}
	are a right action of $M$ on the set $L$ and a left action of $L$ on 
	the set $M$,
	which satisfy the following compatibilities:
	\begin{align}\label{eq:mp-group1}
		(\ell t) \fiz m &= \left(\ell \fiz (t \trid m)\right)(t \fiz m),
		\\ \label{eq:mp-group2}
		\ell \trid (m n ) &=\left(\ell \trid m\right)\left((\ell \fiz m) \trid n \right),
	\end{align} 
	for all $\ell,t \in L$, $m, n \in M$. The following facts are well-known, see \cite{ mackey}:
\end{definition}

\begin{enumerate}[leftmargin=*,label=\rm{(\roman*)}]
	\item
	A matched pair of groups $(M, L, \trid, \fiz)$ gives rise to a group
	$M \bowtie L$, namely the set $M \times L$ with the multiplication
	\begin{align}\label{eq:multiplication-bowtie}
		(m , \ell)(n , t) &= \left(m\left(\ell\trid n\right) , \left(\ell \fiz n\right) t\right),
		& \ell,t &\in L, \ m, n\in M,
	\end{align}
\end{enumerate}
The inclusions $M \hookrightarrow M \bowtie L \hookleftarrow L$
form an exact factorization of $M \bowtie L$.

\medbreak
\begin{enumerate}[resume, leftmargin=*,label=\rm{(\roman*)}]
	\item If $(M, L)$ is an exact factorization of a group $G$, then
	the maps
	\begin{align*}
		\xymatrix{ L& L \times M \ar@{->}[r]^{ \quad\trid } 
			\ar@{->}[l]_{ \fiz \quad}&M}
	\end{align*}
\end{enumerate}
\noindent given by 
\begin{align}\label{eq:defn-actions}
\ell m &= (\ell \trid m)(\ell \fiz m), & m\in M, \ell &\in L,
\end{align} which are well-defined by the definition of exact factorization, are a left and a right action, forming a matched pair 
$(M, L, \trid, \fiz)$. Moreover, there is a natural isomorphism of groups
\begin{align*}
	G &\simeq M \bowtie L. 
\end{align*}
\begin{definition} \label{def-fin-orbit-type}
       A matched pair of groups $(M, L, \trid, \fiz)$ is of finite type if both $M$ and $L$ are finitely generated and each one acts on the other with finite orbits.
\end{definition}

\section{Examples of exact factorizations of metabelian groups} \label{newexample}

\subsection{Wreath product example} \label{ExWr} 
Let $p$ be an odd prime, $\mathbb{F}_p$ the field with $p$ elements. $ \mathbb{F}_p Q$ denotes the group algebra of $Q$ with coefficients in $\mathbb{F}_p$. By definition $$[g,h] = g^{-1} h^{-1} gh \hbox{ and }g^h = h^{-1} g h$$

Consider the following metabelian group $G$:

Generators: $a,x,y$

Relations: $$[x,y] = 1, a^p = 1,a^{xy}= a^x a^y a $$ $$[a^v, a^w] = 1 \hbox{ for all }v = x^{z_1} y^{z_2}, w = x^{s_1} y^{s_2}, z_1, z_2, s_1, s_2 \in \mathbb{Z}$$ 

Note that the normal closure of $a$ in $G$ is an abelian group $A$, note that $A$ is the subgroup generated by all $\{ a^v\ | \ v = x^{z_1} y^{z_2} , z_1, z_2 \in \mathbb{Z} \}$, it is normal in $G$, 
it is abelian but not finitely generated.

Note that $$G = A \rtimes Q, \hbox{ where }Q = \langle x,y \rangle \simeq \mathbb{Z}^2$$

Since $a^p = 1$, $xy = yx$ and $A$ is abelian we can use the following notation for $\lambda = \sum_{q \in Q} z_q q \in \mathbb{F}_p Q$, the group algebra of $Q$ with coefficients in $\mathbb{F}_p$, thus $z_q \in \{ 0,1,\ldots, p-1 \}$ 

$$a^{\lambda} : = \prod_{q \in Q} (a^{z_q})^q$$

In general there is no problem to use any integer $z_q$ and we can reduce it modulo $p$ using the relation $a^p = 1$.

An arbitrary element of $A$ is always of the form $a^{\lambda}$ for some appropriate $\lambda \in \mathbb{F}_p Q$ but this expression is not unique: for $\lambda, \mu \in \mathbb{F}_p Q$

$$a^{\lambda} = a^{\mu} \iff \lambda - \mu \in(xy - x - y-1) \mathbb{F}_p Q$$

This is a corollary of the fact that $a^{xy}= a^x a^y a$ that can be rewritten as $$a^{(xy - x - y-1) } = 1$$

Define $G_1$ the subgroup generated by $a$ and $x$, then $$G_1 = A_1 \rtimes Q_1$$ where $Q_1 = \langle x \rangle$, $A_1$ is the subgroup generated by $ \{ a^{x^z} \}_{z \in \mathbb{Z}}$

Define $G_2$ the subgroup generated by $a^{y-1} =a^y (a^{-1}) $ and $y$ , then $$G_2 = A_2 \rtimes Q_2$$ where $Q_2 = \langle y \rangle$, $A_2$ is the subgroup generated by $ \{a^{(y-1)y^z}\}_{z \in \mathbb{Z}}$

\medskip
\begin{claim}
There is a direct sum decomposition of vector spaces over $\mathbb{F}_p$:
\begin{align*}
\mathbb{F}_p Q &= \mathbb{F}_p[x^{\pm 1}, y^{\pm 1}] = \\ \mathbb{F}_p[x^{\pm 1}] 
&\bigoplus(y-1)\mathbb{F}_p[y^{\pm 1}] \bigoplus(xy - x - y-1) \mathbb{F}_p[x^{\pm 1}, y^{\pm 1}].
\end{align*}
\end{claim}
\begin{proof} Note 
$I = (xy - x -y-1)\mathbb{F}_p[x^{\pm 1}, y^{\pm 1}]$ is an ideal and modulo $I$ we can use $xy = x+ y + 1 $ to get rid of all mixed terms $x^{z_1} y^{z_2}$ for $z_1, z_2 \in \mathbb{Z}$, $z_1 z_2 \not= 0$ i.e.
$$
\mathbb{F}_p[x^{\pm 1}, y^{\pm 1}] = I \oplus ( \oplus_{z_1,z_2 \in \mathbb{Z}, z_1 z_2 = 0}\mathbb{F}_p x^{z_1} y^{z_2})$$ 
If $f \in\oplus_{z_1,z_2 \in \mathbb{Z}, z_1 z_2 = 0}\mathbb{F}_p x^{z_1} y^{z_2}$ then decompose it as $$f = f(x,y) = f(x,1) + (y-1) g(y) \hbox{ mod } I$$
where $g(y) \in \mathbb{F}_p[y^{\pm 1}]$. Hence
$$
\oplus_{z_1,z_2 \in \mathbb{Z}, z_1 z_2 = 0}\mathbb{F}_p x^{z_1} y^{z_2} = \mathbb{F}_p[x^{\pm 1}] \oplus (y-1)\mathbb{F}_p[y^{\pm 1}] \hbox{ mod } I$$

\end{proof} 

\begin{lemma} $G = G_1 G_2$, $G_1 \cap G_2 = 1$ and $G_1$ is not normal in $G$, $G_2$ is not normal in $G$.
\end{lemma}

\begin{proof} A typical element of $A$ is $a^{\lambda}$ for some $\lambda \in \mathbb{F}_p Q$. 
Claim 1 implies that there are unique $\lambda_1 \in\mathbb{F}_p[x^{\pm 1}], \lambda_2 \in(y-1)\mathbb{F}_p[y^{\pm 1}], \lambda_3 \in (xy - x- y-1)\mathbb{F}_p[x^{\pm 1}, y^{\pm 1}]$ such that
$$\lambda = \lambda_1 + \lambda_2 + \lambda_3$$
Then $a^{\lambda} = a^{\lambda_1}a^{\lambda_2} a^{\lambda_3} = a^{\lambda_1}a^{\lambda_2}$. Using that $a^{\lambda_i} \in A_i$ we conclude that $A = A_1 A_2$. Since in Claim 1 we have direct sum we conclude that $A_1 \cap A_2 = 1$. Since $Q = Q_1 Q_2$ and $Q_1 \cap Q_2 = 1$ we get that $G = G_1 G_2$ and $G_1 \cap G_2 = 1$.

$G_1$ is not normal in $G$ since $G_1$ is not invariant under conjugation with $Q_2$ i.e. using that $a \in G_1$ but $a^{y} \not\in A_1 = G_1 \cap A$, so $a^y \not\in G_1$.

$G_2$ is not normal in $G$ since $G_2$ is not invariant under conjugation with $Q_1$ ,i.e., $a^{y-1} \in G_2$ but$$(a^{y-1})^x = a^{(y-1)x}= a^{yx - x} = a^{y+1}\in A_1 A_2 \setminus A_2$$ 
Note that above we used that $p \not= 2$ so $y+1 \not\in (y-1) \mathbb{F}_p[y^{\pm 1}]$. Finally note that$(a^{y-1})^x \not\in G_2$.
\end{proof}

Since $G = G_1 G_2$ is an exact factorization of groups, we have a matched pair of groups $(G_1, G_2, \trid, \fiz)$.

\begin{lemma} \label{finite-orbits}$G_2$ acts via $\trid$ on $G_1$ with finite orbits. $G_1$ acts via $\fiz$ on $G_2$ with finite orbits.
\end{lemma} 

\begin{proof}
It suffices to show that $G_1$ acts on a symmetric set of generators of $G_2$ with finite orbits and that $G_2$ acts on a symmetric set of generators of $G_1$ with finite orbits.

1) Consider $G_1 = \langle a,x \rangle$.
Let $\epsilon = \pm 1$. 

Note that $G_2 = A_2 \rtimes Q_2$ and $A_2$ commutes with $a$. Hence $A_2 \trid a^{\epsilon} = a^{\epsilon}$. Note that
$y a^{\epsilon}= (a^{\epsilon})^{y^{-1}} y = a^{\epsilon} a ^{ - \epsilon (y-1) y^{-1}} y \in a^{\epsilon} G_2$, hence $y \trid a^{\epsilon} = a^{\epsilon}$. Thus $G_2 \trid a^{\epsilon} = a^{\epsilon}$.

Since $y$ and $x$ commute we have that $y^z \trid x^{\epsilon} = x^{\epsilon}$ for all $z \in \mathbb{Z}$. A typical element of $A_2$ is $a^{(y-1) f(y)}$for $f(y) \in \mathbb{Z}[y^{\pm 1}]$, then we have in $G$
$$ a^{(y-1) f(y)} x^{\epsilon} = x^{\epsilon} a^{(y-1) f(y) x^{\epsilon}} = x^{\epsilon} a^{(y-1) x^{\epsilon} f(y) }$$
Note that $y^i x^{\epsilon}
\in\mathbb{F}_p[y^{\pm 1}] + \mathbb{F}_p x^{\epsilon} + I$ for every $i \in \mathbb{Z}$, hence 
$$x^{\epsilon} a^{(y-1) x^{\epsilon} f(y) }\in x^{\epsilon} a^{\mathbb{F}_p + \mathbb{F}_p x^{\epsilon} } a^{(y-1) \mathbb{F}_p[y^{\pm 1}]} \subseteq x^{\epsilon} a^{\mathbb{F}_p + \mathbb{F}_p x^{\epsilon} }G_2$$
Then $G_2 \trid x^{\epsilon} = A_2 \trid ( Q_2 \trid x^{\epsilon}) = A_2 \trid x^{\epsilon} \subseteq x^{\epsilon} a^{\mathbb{F}_p + \mathbb{F}_p x^{\epsilon} }$ is finite.

2) The fact that $\{ a^{\pm(y-1)}, y^{\pm 1} \} \fiz G_1$ is finite is proved in a similar way.
\end{proof}

\begin{lemma}\label{faithfulaction} In $G = G_1 \bowtie G_2$ we have that $G_1$ acts faithfully on $G_2$ and $G_2$ acts faithfully on $G_1$.
\end{lemma} 

\begin{proof}
Note that each of the groups $G_1$ and $G_2$ is isomorphic to $\mathbb{F}_p \wr \mathbb{Z}$. Every proper quotient of $\mathbb{F}_p \wr \mathbb{Z}$ is either finite or abelian-by-finite.

Let $B$ be the automaton associated to
the exact factorization $G = G_1 \bowtie G_2$. By Theorem \ref{NonGromov} or Theorem \ref{NonGromov2} $G_B$ is either finite or has exponential growth, in particular cannot be abelian-by-finite. Then
if at least one of the actions is not faithful then $G_B$ or $G_{\partial B}^{op}$ is a proper quotient of $G_2$ or $G_1$, hence is finite, hence both are finite. Then $K =Ker(G_1 \to G_{\partial B}^{op})$ and $N = Ker(G_2 \to G_B)$ are normal subgroups in $G$ each of finite index in $G_1$ and $G_2$ respectively. 

 Note $A_1 \simeq \mathbb{F}_p[x^{\pm 1}]$ is PID, hence $K \cap A_1 =a^{f(x) \mathbb{F}_p[x^{\pm 1}]} $ for some $f(x) \in \mathbb{F}_p[x^{\pm 1}] \setminus \{ 0 \}$. Since $K$ is normal in $G$ it is invariant under conjugation with $y^{\pm 1} $ and the invertible elements of $\mathbb{F}_p[[x^{\pm 1}]]$ are $\cup_{j \in \mathbb{Z}} \mathbb{F}_p x^j \setminus \{ 0 \}$, we conclude that for some $j \in \mathbb{Z}, k \in \mathbb{F}_p \setminus \{ 0 \}$ we have $f(x) y \in f(x) x^j k+ I$ in $\mathbb{F}_p[x^{\pm 1}, y^{\pm 1}]$. Hence $f(x) ( y - k x^j) \in I$, a contradiction since $I = ( xy - x- y -1) \mathbb{F}_p[[x^{\pm 1}, y^{\pm 1}]]$ and $\mathbb{F}_p[[x^{\pm 1}, y^{\pm 1}]]/I$ is a domain.
\end{proof}

We summarize the constructed example.

\begin{theorem}
There is a metabelian group $G = G_1 \bowtie G_2$ where $G_1 \simeq G_2 \simeq \mathbb{F}_p \wr \mathbb{Z}$, $p$ odd prime. Furthermore

a) the mutual actions of $G_1$ and $G_2$ are faithful,

b) $G_1$ acts on $G_2$ with finite orbits and $G_2$ acts on $G_1$ with finite orbits.
\end{theorem}

{\begin{remark} \label{generalFran}
The above proof can be extended with practically the same proof to give an exact factorization $G_1 \bowtie G_2$ of $G_1 \simeq G_2 \simeq M \wr \mathbb{Z}$ where $M$ is an abelian finite group of odd order. We have $G_1 = A_1 \rtimes \langle x \rangle $ where $A_1$ is the normal closure of $M$, so $A_1 \simeq \oplus_{i \in \mathbb{Z}} M^{x^i}$ and $G_2 = A_2 \rtimes \langle y \rangle$, where $A_2\simeq\oplus_{i \in \mathbb{Z}} M^{(y-1) y^i} $ is the normal closure of $M^{y-1}$ in $G_2$. Note that by definition $m^{y-1} = m^y m^{-1}$ and this requires that $M$ should be abelian since
we need that $(m_1m_2)^{y-1} = m_1^{y-1} m_2^{y-1}$ that is equivalent to $(m_1 m_2)^y (m_1 m_2)^{-1} = m_1^{y} m_1^{-1} m_2^{y} m_2^{-1}$. The last using that $M^y$ and $M$ commute (another requirement we need to use the previous proof) reduces to $(m_1 m_2)^{-1} = m_1^{-1} m_2^{-1}$. This gives a new way of proving that $M \wr \mathbb{Z}$ can be generated by a bi-reversible automaton, that was already proved by Francoeur in \cite{Fran}, but here the dual is the same group and though in \cite{Fran} the dual group is not calculated it is likely $(M \oplus M) \wr \mathbb{Z}$ since that is the case when $M = \mathbb{F}_2$ and the automaton constructed in \cite{Fran} is very asymetrical, i.e., states $M$ and alphabet $M \times M$.

\end{remark}

\subsection{Another metabelian example}

Let $p > 3$ be a prime integer.
Consider the following metabelian group $G$:

Generators: $a,x_1, x_2,y$

Relations: $$[x_1,y] = 1, [x_2,y] =1, [x_1, x_2] = 1, a^p = 1,$$ $$[a^v, a^w] = 1 \hbox{ for all }v = x_1^{z_1} x_2^{z_2} y^{z_3}, w = x_1^{s_1} x_2^{s_2} y^{s_3}, z_i, s_i \in \mathbb{Z},$$ and $$a^{x_1y}= a^{x_1} a^y a,\ a^{x_2y}= a^{x_2} a^y a^2, a^{ 3x_1} a^{ - 2x_2} a^{ -1} = 1$$ 

Let $A$ be the subgroup generated by all $\{ a^v\ | \ v = x_1^{z_1} x_2^{z_2} y^{z_3} , z
_i \in \mathbb{Z} \}$, it is normal in $G$ and abelian and 
$$G = A \rtimes Q, \hbox{ where }Q = \langle x_1, x_2,y \rangle \simeq \mathbb{Z}^3$$
As before for $\lambda = \sum_{q \in Q} z_q q \in \mathbb{F}_p Q$, the group algebra of $Q$ with coefficients in $\mathbb{F}_p$, thus $z_q \in \{ 0,1,\ldots, p-1 \}$ 
$$a^{\lambda} : = \prod_{q \in Q} (a^{z_q})^q$$

An arbitrary element of $A$ is always of the form $a^{\lambda}$ for some $\lambda \in \mathbb{F}_p Q$ and for $\lambda, \mu \in \mathbb{F}_p Q$
and
$a^{\lambda} = a^{\mu}$ if and only if
$$\lambda - \mu \in(x_1y - x_1 - y-1) \mathbb{F}_p Q + (x_2y - x_2 - y -  2) \mathbb{F}_p Q + ( 3 x_1 - 2 x_2 -1) \mathbb{F}_pQ$$
Define $G_1$ the subgroup generated by $a$, $x_1$ and $x_2$, then $$G_1 = A_1 \rtimes Q_1$$ where $Q_1 = \langle x_1, x_2 \rangle$, $A_1$ is the subgroup generated by $ \{ a^{x_1^{z_1} x_2^{z_2}} \}_{z_i \in \mathbb{Z}}$

Define $G_2$ the subgroup generated by $a^{y-1} =a^y (a^{-1}) $ and $y$ , then $$G_2 = A_2 \rtimes Q_2$$ where $Q_2 = \langle y \rangle$, $A_2$ is the subgroup generated by $ \{a^{(y-1)y^z}\}_{z \in \mathbb{Z}}$

Let $$I= (x_1y - x_1 - y-1) \mathbb{F}_p Q + (x_2y - x_2 - y -  2 ) \mathbb{F}_p Q + ( 3 x_1 - 2 x_2 -1) \mathbb{F}_pQ$$
and
$$J = ( 3 x_1 - 2 x_2 -1) \mathbb{F}_p [x_1^{\pm 1}, x_2^{\pm 1}]$$

\medskip
{\bf Claim 1} {\it There is a direct sum decomposition ( as vector spaces over $\mathbb{F}_p$)

$$\mathbb{F}_p Q = \mathbb{F}_p[x_1^{\pm 1}, x_2^{\pm 1} , y^{\pm 1}] =(\mathbb{F}_p[x_1^{\pm 1}, x_2^{\pm 1}]/ J) \bigoplus(y-1) \mathbb{F}_p[y^{\pm 1}] \bigoplus I$$}

\begin{proof} We use $x_1y - x_1 -y-1, x_2 y - x_2 - y -2 \in I$ 
 to get rid of all mixed terms $x_i^{z_1} y^{z_2}$ for $z_1, z_2 \in \mathbb{Z}$, $z_1 z_2 \not= 0$. 
 Note that modulo $I$ we have $(x_1-1) (y-1) = 2$ and $(x_2-1) (y-1) = 3$. Hence $0 = 3.2 - 2.3 = (3(x_1-1) - 2(x_2-1)) (y-1) $ but this is consistent with $3 x_1 - 2x_2 -1 \in I$.
\end{proof} 

\begin{lemma} $G = G_1 G_2$, $G_1 \cap G_2 = 1$ and $G_1$ is not normal in $G$, $G_2$ is not normal in $G$.
\end{lemma}

\begin{proof} The first part follows from Claim 1.

$G_1$ is not normal in $G$ since $a^{y} \not\in A_1 = G_1 \cap A$, so $a^y \not\in G_1$.

$G_2$ is not normal in $G$ since $(a^{y-1})^{x_1} = a^{y x_1 - x_1} = a^{y+1} \not\in G_2$.
\end{proof}

Since $G = G_1 G_2$ is an exact factorization of groups, we have a matched pair of groups $(G_1, G_2, \trid, \fiz)$.

\begin{lemma} $G_2$ acts via $\trid$ on $G_1$ with finite orbits. $G_1$ acts via $\fiz$ on $G_2$ with finite orbits.
\end{lemma} 

\begin{proof}
It suffices to show that $G_1$ acts on a symmetric set of generators of $G_2$ with finite orbits and that $G_2$ acts on a symmetric set of generators of $G_1$ with finite orbits.

1) Consider $G_1 = \langle a,x_1, x_2 \rangle$.
Let $\epsilon = \pm 1$. 

Note that $G_2 = A_2 \rtimes Q_2$ and $A_2$ commutes with $a$. Hence $G_2 \trid a^{\epsilon} = a^{\epsilon}$ exactly as in the proof of Lemma \ref{finite-orbits}.

Since $y$ and $x_i$ commute $y^z \trid x_i^{\epsilon} = x_i^{\epsilon}$ for all $z \in \mathbb{Z}$, $i = 1,2$. 
We can repeat the calculation from Lemma \ref{finite-orbits} with $x$ substituted with $x_i$. Note what is important in the calculation in Lemma \ref{finite-orbits} is not that $(x-1)(y-1) = 2$ but that $(x-1)(y-1) \in \mathbb{F}_p$.

2) The fact that $\{ a^{\pm(y-1)}, y^{\pm 1} \} \fiz G_1$ is finite is proved in a similar way.
\end{proof}

\begin{lemma}In $G = G_1 \bowtie G_2$ we have that $G_1$ acts faithfully on $G_2$ and $G_2$ acts faithfully on $G_1$.
\end{lemma}

\begin{proof}
Suffices to check that no non-trivial normal subgroup of $G_1$ is normal in $G$ and that no non-trivial normal subgroup of $G_2$ is normal in $G$.
For $G_2 \simeq \mathbb{F}_p \wr \mathbb{Z}$ it follows by the same argument as in Lemma \ref{faithfulaction}.

 Note $A_1 \simeq \mathbb{F}_p[x_1^{\pm 1}, x_2^{\pm 1}]/ J$ . Suppose $K$ is a proper ideal of $A_1$ that is a normal subgroup in $G$, hence $Ky \subseteq K$ in  $\mathbb{F}_p[x_1^{\pm 1}, x_2^{\pm 1} , y^{\pm 1}]/ I$. Let $f \in (K \setminus \{ 0 \}) \cap \mathbb{F}_p[x_1, x_2]$ be of minimal total degree. Then $f = z_0 + g(x_1-1, x_2 - 1)$, where $z_0 \in \mathbb{F}_p$ and $(x_1 - 1) (y-1) = 1 $ and $(x_2 - 1) (y-1) = 2$ implies that the product  $f(y-1)$ is of smaller degree or is 0. If $f ( y-1) = 0$ this implies that $y-1$ is a zero divisor in $\mathbb{F}_p Q/ I$, a contradiction.

Every non-trivial normal subgroup of $G_1$ intersects non-trivially $A_1$ because no non-trivial element of $Q_1$ acts trivially on $A_1$ via conjugation. 
\end{proof}

We summarize the constructed example.

\begin{theorem}
There is a metabelian group $G = G_1 \bowtie G_2$ where $G_1 \simeq (\mathbb{F}_p [x_1^{\pm 1}, x_2^{\pm 1}]/ (3 x_1 - 2 x_2 -1) ) \rtimes Q_1$, where $Q_1 = \langle x_1, x_2 \rangle \simeq \mathbb{Z}^2$ and $G_2 \simeq \mathbb{F}_p \wr \mathbb{Z}$, $p > 3$ is a prime. Furthermore 

a) the mutual actions of $G_1$ and $G_2$ are faithful,

b) $G_1$ acts on $G_2$ with finite orbits and $G_2$ acts on $G_1$ with finite orbits.
\end{theorem}

\begin{remark} \label{example-meta3}
The above construction could be further generalized with $Q_1 = \langle x_1, \ldots, x_n \rangle \simeq \mathbb{Z}^n$, $p > n+1$ a prime  and relations of $A$ as $\mathbb{F}_p Q$-module : $ (x_1 - 1)(y-1) = 2, (x_2 -1) (y-1) = 3, \ldots, (x_n - 1) (y-1) = n+1, (j+1)(x_i-1) - (i+1)(x_j-1) = 0 $ for $ 1 \leq i < j \leq n$  i.e. $A = \mathbb{F}_p Q/ I$, where $Q = \langle x_1, \ldots, x_n, y \rangle \simeq \mathbb{Z}^{n+1}$ and $I$ the ideal of $\mathbb{Z} Q$ generated by $ (x_1 - 1)(y-1) - 2, (x_2 -1) (y-1) - 3, \ldots,(x_i-1)(y-1) - i-1, \ldots, (x_n - 1) (y-1) -( n+1), (j+1)(x_i-1) - (i+1)(x_j-1)$ for all $ 1 \leq i < j \leq n$. 
\end{remark}

\section{Exact factorizations in group theory vs bi-reversible automata}

 \subsection{The Burger-Mozes-Wise groups} \label{BMWgroups}

 Consider the group
$$\Lambda = \langle a_1, \ldots, a_m, b_1, \ldots, b_n \ | \ R(m,n) \rangle$$ where $R(m,n)$ contains $mn$ relations of the type 
$$b_j a_i = a_k^{\pm 1} b_s^{\pm 1}$$ that satisfy the following condition: 

We draw a graph $\Delta$ with vertices $a_1^{\pm 1}, \ldots,$ 
$ a_m^{\pm 1}, b_1^{\pm 1}, \ldots, b_n^{\pm 1}$ and for every relation $b_j a_ib_s^{\epsilon_2} a_k^{\epsilon_1}= 1$, for some 
$\epsilon_1, \epsilon_2 \in \{ \pm 1 \}$, we draw a close path in $\Delta$ that passes consecutively through the vertices $b_j, a_i,b_s^{\epsilon_2}, a_k^{\epsilon_1}, b_j$. 

The same is done for the relation $1 = (b_j a_ib_s^{\epsilon_2} a_k^{\epsilon_1})^{-1} = a_k^{\- \epsilon_1} b_s^{- \epsilon_2} a_i^{-1}  b_j^{-1}$, thus we draw $2mn$ paths in $\Delta$. The condition imposed on $R(m,n)$ is that $\Delta$ is a bipartite graph such that every element of $\{ a_1^{\pm 1} , \ldots, a_m^{\pm 1} \}$ is connected to every element of $\{ b_1^{\pm 1}, \ldots, b_n^{\pm 1} \}$.

The above combinatorial condition, we call it the bipartite condition,allows us to decompose $$\Lambda = F_m \bowtie F_n $$ where $F_m = \langle a_1, \ldots a_m \rangle$, $F_n = \langle b_1, \ldots, b_n \rangle$ are free groups of free rank $n$ and $m$ respectively.

\begin{lemma} In the decomposition $\Lambda = F_m\bowtie F_n $ we always have that $F_m$ acts on $F_n$ with finite orbits and $F_n$ acts on $F_m$ with finite orbits.
\end{lemma}

\begin{proof}
In the general case if $b \in F_m$ is a reduced word (i.e. no letter and its inverse are next to each other) of length $k$ then for every $ a \in  F_n$ we have $ a \triangleright b$ is an element of $F_n$ that is a reduced word of length $k$. As there are only finitely many of those we deduce that the action of $F_n$ on $F_m$ has always finite orbits. Similarly the action of $F_m$ on $F_n$ has always finite orbits.
\end{proof}

{\medskip
 The following example was first considered in \cite{Wise}*{Section II.2.1} 
$\Lambda = \langle a_1, a_2, b_1, b_2, b_3 \rangle$ with relations 
\begin{align*}
a_1b_2a_1^{-1}b_1^{-1} &= a_2b_2a^{-1}_2 b_1^{-1} =
a_1b_3a_2^{-1} b_3^{-1}
= a_1b_1a^{-1}_2 b^{-1}_2 
\\
&= a_2b_1a^{-1}_1 b_3^{-1}= a_2b_3a_1^{-1} b^{-1}_2 = 1.
\end{align*}

Thus $\Lambda = F_3 \bowtie F_2$ where $F_2 = \langle a_1, a_2 \rangle$ and $F_3 = \langle b_1, b_2, b_3 \rangle$ 
 }

\subsection{Preliminaries on self-similar actions} \label{section-selfsimilar-actions}

A monoid $H$ is a Zappa-Sz\'ep product of submonoids $A$ and $B$ if $M = AB$ and $A \cap B = 1$.

\begin{theorem}
\label{SelfSim}
a) \cite{Law}*{Thm 3.7}(Perrot) A monoid is a left Rees monoid (which is not a group) if and
only if it is isomorphic to a Zappa - Sz\'ep product of a free monoid by a group. Furthermore, Zappa - Sz\'ep products of free monoids by groups determine, and are determined
by, actions satisfying some axioms(SS1) -(SS8).
 
 b) \cite{Law}*{Lemma 5.1}
 Let $G$ act on $X$ on the left, with the action denoted by $(g, x) \to g \cdot x$. We
assume also that $g \cdot 1$ is defined and equals 1. Let there be a function $G \times X \to  G$
given by $(g, x)\to g|_x$ such that $1|_x = 1$ for all $x \in X$ and $(gh)|_x = g|_{h \cdot x} h|_x$. Then
this data can be used to define a unique action of $G$ on $X^*$ extending the given data
and satisfying axioms (SS1) - (SS8).

 c) \cite{Law}*{Proposition 5.2} $G$ acts on $X^*$
 in such a way that axioms (SS1) - (SS8) hold if and
only if (G,X) is a self-similar group action in the sense of Definition 1.5.6 of \cite{Nekr}.
\end{theorem} 

The axioms SS1- SS8 require that for each $x \in X, g \in G$ there is an element $g |_x \in G$:

(SS1)$ 1 \cdot x = x$

(SS2) $ (gh) \cdot x = g \cdot (h \cdot x)$

(SS3) $g \cdot 1 = 1$

(SS4) $ g \cdot (xy) = (g \cdot x)(g|_x \cdot y)$

(SS5) $g|_1 = g$

(SS6) $g|_{xy} = (g|_{x} )|_y $

(SS7) $1|_{x} = 1$

(SS8) $(gh)|_{x} = g|_{h \cdot x} h|_x$ 

\medskip
We briefly elaborate on the above result.
 If $X$ is a set we can construct the free monoid $X^*$. There is a corresponding tree (with a root $\emptyset$) with vertices the elements of $X^*$ and where each vertex $v \in X^*$ has precisely $|X|$ descendants, the descendants are the elements $ vx$ for $x \in X$.
If $G$ acts on $X$ with axioms (SS1)-(SS8) then $G$ acts on $X^*$ via
\begin{equation} \label{self-similaraction} g \cdot (x_1 \cdots x_n) = (g \cdot x_1)(g|_{x_1}
\cdot x_2) \cdots (g|_{x_1\cdots x_{n - 1}}
\cdot x_n)
\end{equation}
and this is a self-similar action on $X^*$ as defined in \cite{Nekr}.
Note that by definition $G$ is a self-similar group if there is a self-similar faithful action ( i.e. the kernel of the action is trivial) on some free monoid $X^*$ with $2 \leq |X| < \infty $.
In a self-similar group $G$ for each $g \in G$ the element $g$ induces some permutation on the first layer $X$ of the tree $X^*$. The elements $g |_x$ for $x \in X$ that are some permutations of the tree, are called the states of $g$, and each such state is an element of $G$ (this explains the terminology
self-similar as $G$ replicates itself on the levels below). The monoid $$H = X^* G$$
can be considered with elements $h = (w,g)$, for $w \in X^*$ and $g \in G$, by abuse of notation write $h = wg$. The product structure in the monoid $H$ is determined by $g w = u g |_w$ where $u = g \cdot w \in X^n$ if $w \in X^n$. We can view the decomposition $H = X^* G$ as exact factorization of free monoid with a group.

{\subsection{Aplications}

\begin{lemma}\label{self-sim1} Let \begin{equation} \label{starting-point} H = F \bowtie G\end{equation}be some exact factorization with $F$ a free group with a finite free basis $Y$. Denote by $X$ the disjoint union of $Y \cup Y^{-1}$. 
Suppose furthermore that for every $g \in G$
\begin{equation}
 g \trid - : X \to X \hbox{ is a permutation of } X
\end{equation} 
Then 

a) $G$ acts in a self-similar way on $X^*$.
Note that in the free monoid $X^*$ we do not cancel subwords of the type $x x^{-1}$ and $x^{-1} x$. 

b) The kernel $N$ of the action of $G$ on the tree $X^*$ is the core of $G$ in $H$ i.e. $N = \cap_{h \in H} h G h^{-1}$

c) $G$ acts with finite orbits on $X^*$
\end{lemma}

\begin{proof}
a) We define \begin{equation}\label{action1} g \cdot x = g \trid x \hbox{ for } g \in G, x \in X\end{equation} and then extend it using the axiom (SS4). 
To apply Theorem \ref{SelfSim} need to check that SS8 hold.

b) $g \in N$ if and only if for every $f \in F$ we have that $g f = f g_1$ for some $g_1 \in G$ i.e. $g= f g_1 f^{-1} \in f G f^{-1}$, so $N= \cap_{f \in F} f G f^{-1} = \cap_{h \in H} h G h^{-1}$ is normal subgroup of $H$.

c) If $v \in X^n$ then $G \trid v \in X^n$ and $X^n$ is finite since $X$ is finite.
\end{proof}

\subsection{Preliminaries on automata} \label{IntroMealy}
\begin{definition}
An (Mealy) automaton
$$A= (S, X, \lambda)$$
contains a set of states $S$, a set of letters ( i.e. an alphabet) $X$ and a map
$$\lambda: S \times X \to X \times S$$
The automaton is finite if $S$ and $X$ are finite sets. 
\end{definition}
Note that $\lambda$ induces a left action of the free monoid $S^*$ on $X^*$ in the following way: if 
 $\lambda(s,x) = (x_0,s_0)$ then $s \cdot x= x_0$
 and using the notation of Theorem \ref{SelfSim} $s |_x = s_0$.
 Then the general action of $s\in S$ on $x_1 \ldots x_k \in X^k$ is given by \eqref{self-similaraction}.
 The monoid generated by the automaton $A$, denoted by $M_A$, is the monoid generated by the image of $S$ in $Maps(X^* \to X^*)$.

Dually we can view $X$ acting on the right on the free monoid $S^*$ with $s \circ x = s_0$ for $\lambda(s,x) = (x_0,s_0)$ and $x |_s = x_0$ and we apply for the general action of $x$ on the right on $S^*$ a formula dual to \eqref{self-similaraction}.
The dual automaton $$\partial A = (X^{-1}, S^{-1}, \delta)$$ is defined by $\delta(x^{-1}, s^{-1}) = (s_0^{-1}, x_0^{-1})$ if $\lambda(s,x) = (x_0, s_0)$. This dual automaton generates a monoid $M_{\partial A}$ that comes from an action of $(X^{-1})^*$ on the left on $(S^{-1})^*$. By taking formal inverses we get an action of $X^*$ on the right on $S^*$ that is precisely the action explained at the beginning of the paragraph. Thus the action of $X^*$ on the right on $S^*$ determines a monoid $M_{\partial A}^{op}$ that is anti-isomorphic to $M_{\partial A}$.

\begin{definition} Let $A = (S, X, \lambda)$ be an automaton and $p_X: X \times S \to X$, $p_S : X \times S \to S$ be the canonical projections.

An automaton $A$ is bi-reversible if 

a) $\lambda$ is left non-degenerate (i.e. $ p_X \lambda(s, -): X \to X$ is a permutation for every $s \in S$), 

b) $\lambda$ is right non-degenerate (i.e. $p_S \lambda (-, x) : S \to S$ is a permutation for every $x \in X$) 

c) $\lambda$ is bijective.
\end{definition}
When $\lambda$ is left non-degenerate then $S$ acts on $X^*$ by permutations. The group generated by the automaton $A$, denoted by $G_A$, is the subgroup of $Sym(X^*)$ generated by the images of the elements of $S$.

There is a special graph $\Gamma_A$ associated to a general finite automaton A.
Its vertex set is the disjoint union 
$S \cup S^{-1} \cup X \cup X^{-1}$
and each $\lambda(s,x) = (x_0, s_0)$ contributes with 
the edges $(s, x), (s^{-1}, x_0),$
$ (s_0, x^{-1}),$
$ (s_0^{-1}, x_0^{-1})$.

\begin{prop} \cite{Bo-Ki}*{Proposition2.6}, \cite{Wise}*{Proposition2.6}
A finite automaton $A$ is bi-reversible if and only if $\Gamma_A$ is a complete bipartite graph. Note that when this happens, the bipartite structure links every vertex of $S \cup S^{-1}$ with every vertex of $X \cup X^{-1}$.
\end{prop}

In \cite{Bo-Ki}*{\S\, 3.3} it was shown that when $A$ is bi-reversible the left action of $S^*$ on $X^*$ and the corresponding right action of $X^*$ on $S^*$ can be lifted to left action of $F_S$ the free group with basis $S$ on the free group $F_X$ with basis $X$ and the corresponding right action of $F_X$ on $F_S$. This matched pair of groups $(F_X, F_S, \trid, \fiz)$ gives one Burger-Mozes-Wise group $F_X \bowtie F_S$.

For a subgroup $C$ of a group $H$ the core of $C$ in $H$ is the maximal normal subgroup of $H$ that is contained in $C$ i.e. $\cap_{g \in H} C^g$. 

\begin{theorem} \cite{Bo-Ki}*{Theorem 3.6, Corollary 3.7} \label{BoKiActions} 

a) $G_A \simeq F_S/ N_A$ where $N_A$ is the kernel of the left action of $F_S$ on $F_X$ and $N_A$ is the core of $F_S$ in $F_X \bowtie F_S$. 

b) $G_{\partial A} \simeq F_X/ K_A$ where $K_A$ is the kernel of the right action of $F_X$ on $F_S$ and $K_A$ is the core of $F_X$ in $F_X \bowtie F_S$. 

c)\cite{Wise} If $A$ is bi-reversible that $G_A$ is finite if and only if $G_{\partial A}$ is finite.

\end{theorem}

Actually the right statement b) is that $G_{\partial A}$ is anti-isomorphic to $F_X/ K_A$ but since every two groups that are anti-isomorphic are isomorphic too the way cited is correct too. Indeed if $f : H \to G$ is an antiisomorphism then $\theta f$ an isomorphism, where $\theta: G \to G$ sends $g$ to $g^{-1}$.Still we cannot use this trick for monoids, from now on we will used b) in the following form
$$
G_{\partial A}^{op} \simeq F_X/ K_A
$$
where $G_{\partial A}^{op} = \langle X \rangle$ is anti-isomorphic a $G_{\partial A} = \langle X^{-1} \rangle$.

\subsection{The general correspondence between finite orbit matched pairs of groups and bi-reversible automata} \label{pairsvsautomata}

Let $(M, L, \trid, \fiz)$ be a matched pair of groups. Recall that by Definition \ref{def-fin-orbit-type}  the matched pair $(M, L, \trid, \fiz)$ has finite orbit type if $M$ acts (via $\fiz$) on $L$ with finite orbits, $L$ acts (via $\trid$) on $M$ with finite orbits and both $M$ and $L$ are finitely generated. 
	
	A subset $X$ of $M$ (resp. $Y$ of $L$) is called $L$-invariant ( resp. $M$-invariant) if $L \trid X  \subseteq  X$ ( resp. $Y \fiz M  \subseteq Y$). 
	For a subset $X$ of $M$ (resp. $Y$ of $L$) define $X^{-1} = \{ x^{-1} \ | \ x \in X \}$ ( resp. $Y^{-1} = \{ y^{-1} \ | \ y \in Y \}$).
	 A subset $X$ of $M$ (resp. $Y$ of $L$) is called symmetric if $X = X^{-1}$ ( resp. $Y = Y^{-1}$).

	\begin{lemma} Let $(M, L, \trid, \fiz)$ be a matched pair of groups. Then the following are equivalent:
	
	a) $(M, L, \trid, \fiz)$ is of finite orbit type,
	
	b) $M$ has a finite generating set ${X}$ that is $L$-invariant and $L$ has a finite generating set $S$ that is $M$-invariant i.e. $L \trid {X} = {X}$ and $S \fiz M =S$,
	
	c) $M$ has a finite symmetric generating set $\widetilde{X}$ that is $L$-invariant and $L$ has a finite symmetric generating set $\widetilde{S}$ that is $M$-invariant.
	\end{lemma}
	
	\begin{proof}a) implies b) Let $X_0$ be any finite generating set of $M$ and $S_0$ be any finite generating set of $L$.
	Then define ${X}$ as the $L$-invariant subset of $M$ generated by $X_0$ i.e. ${X}$ is the union of all $L$-orbits generated by elements of $X_0$. Similarly $S$ is defined as the $M$-invariant subset of $L$ generated by $S_0$.
	
	b) implies c) Define $\widetilde{X} = {X} \cup {X}^{-1}$ and $\widetilde{S} = S \cup S^{-1}$. By \eqref{eq:mp-group2}
	 $ 1 = \ell \trid 1 = \left(\ell \trid m\right)\left((\ell \fiz m) \trid m^{-1} \right)$, hence $ \left(\ell \trid m\right)^{-1} = (\ell \fiz m) \trid m^{-1} $. This implies that $\widetilde{X}$ is $L$-invariant. Similarly $\widetilde{S}$ is $M$-invariant.
	
	c) implies a) Let $m \in M$. Since $X$ is a symmetric generating set of $M$ we have $m = x_1 \ldots x_k$ for some $x_1, \ldots, x_k \in X$. Then by \eqref{eq:mp-group2} $L \trid m \subseteq (L \trid x_1) (L \trid x_2) \ldots (L \trid x_k) \subseteq X^k$ and $X^k$ is finite since $X$ is finite. Thus any $L$-orbit in $M$ is finite. Similarly any $M$-orbit in $L$ is finite.
	\end{proof}

\begin{definition} Let $(M, L, \trid, \fiz)$ and $(M_1, L_1, \trid_1, \fiz_1)$
be matched pairs of groups. We say that $(M_1, L_1, \trid_1, \fiz_1)$ is a quotient of $(M, L, \trid, \fiz)$ if $M_1$ is a quotient of $M$, $L_1$ is a quotient of $L$, the action $\trid_1$ is induced by $\trid$ and the action $\fiz_1$ is induced by $\fiz$. By abuse of notation we can write $\trid$ for $\trid_1$ and $\fiz$ for $\fiz_1$.
\end{definition}

\begin{definition} Let $A = (S, X, r)$ and $A_0 = (S_0, X_0, r_0)$ be automata, so $r : S \times X \to X \times S$ and $r_0: S_0 \times X_0 \to X_0 \times S_0$. We say that $A_0$ is a quotient of $A$ if there are surjective maps $p_1 :S \to S_0$ and $p_2 : X \to X_0$ that commute with $r$ and $r_0$ i.e. $r_0 (p_1(s), p_2(x)) = (p_2(x_1), p_1(s_1))$ where $r(s,x) = (x_1, s_1)$.
\end{definition}

	\begin{prop} \label{Importante} Let $(M, L, \trid, \fiz)$ be a matched pair of groups of finite orbit type with $M \not= 1 \not= L$. Then:

\medbreak
\begin{enumerate}[leftmargin=*,label=\rm{(\alph*)}]
\item There is a matched pair of groups $(F_X, F_S, \trid, \fiz)$, where both $F_X$ and ${F}_S$ 
are finitely generated free groups, such that $(M, L, \trid, \fiz)$ is a quotient of 
 $(F_X, {F}_S, \trid, \fiz)$.

\medbreak
\item  There  is a finite bi-reversible automaton $A$ uniquely determined by the matched pair of groups $(F_X, {F}_S, \trid, \fiz)$ such that $(G_{\partial A}^{op}, G_{ A}, \trid, \fiz)$ is a quotient of $(M, L, \trid, \fiz)$.

\medbreak
\item If $(M_0, L_0, \trid, \fiz)$ is a matched pair of groups,
with $M_0 \not= 1 \not= L_0$, such 
that it is a quotient of $(M, L, \trid, \fiz)$, 
then there is a quotient automaton $A_0$ of $A$ 
such that $(G_{ \partial A_0}^{op}, G_{A_0}, \trid, \fiz)$ 
is a quotient of $(M_0, L_0, \trid, \fiz)$

\medbreak
\item  In the matched pair of groups $(G_{\partial A}^{op}, G_{ A}, \trid, \fiz)$ the group $G_A$ acts faithfully on $G_{\partial A}^{op}$ and the group $G_{\partial A}^{op}$ acts faithfully on $G_A$ if $G_{\partial A}^{op} \not= 1$ and $G_A \not= 1$.
 \end{enumerate}
\end{prop}

\begin{proof} a)Let $X$ be an $L$-invariant finite generating set of $M$ and $S$ be an $M$-invariant finite generating set of $L$. Write $X = \{ x_1, \ldots, x_n \}$ and $S = \{ s_1, \ldots, s_m \}$ then for every $ 1 \leq i \leq m, 1 \leq j \leq n$ we have relations in $M \bowtie L$
\begin{equation} \label{automatondef} s_i x_j = x_{\alpha(i,j)} s_{\beta(i,j)} \end{equation} 
This defines a map $r: S \times X \to X \times S$ given by $r(s_i, x_j) = (x_{\alpha(i,j)}, s_{\beta(i,j)})$.
We claim that the automaton $A$ is bi-reversible. Indeed since this automaton comes from exact factorization of groups we have that the maps $r (s, -)$ and $r(-, x)$ are bijective i.e. $r$ is degenerate. It is easy to check that $r$ is injective. Indeed if $r(s_i, x_j) = r(s_{i_0}, x_{j_0})$ then in $M \bowtie L$ we have $s_i x_j = s_{i_0} x_{j_0}$, hence $s_i^{-1} s_{i_0} = x_j x_{j_0}^{-1} \in M \cap L = 1$.

Since $X$ and $S$ are finite we conclude that $r$ is bijective, so
 $A$ is bi-reversible. But then $\Gamma_A$ is a complete bipartite graph i.e. the bipartite condition of the definition of the Burger-Mozes-Wise groups holds. The link between the Burger-Mozes-Wise groups  and bireversible automata was discovered first by Glasner and Mozes in\cite{G-M}.
 
Let $$\Lambda = \langle F_0 \ | \ \hbox{ relations in } \eqref{automatondef}
\rangle$$
be the corresponding Burger-Mozes-Wise group, where 
 $F_0$ is the free group with a free basis the disjoint union $X \cup S$.
Thus $$\Lambda \simeq F_X \bowtie {F}_S$$ where $(F_X, {F}_S, \trid, \fiz)$ is a matched pair of groups with actions induced by \eqref{automatondef}, where $F_X$ is the subgroup generated by $X$ and ${F}_S$ is the subgroup generated by $S$. The fact that $F_X$ is free with a free basis $X$ and ${F}_S$ is free with a free basis $S$ is a corollary of the normal form of the elements in $\Lambda$ \cite{Wise}.

b) 
Let $J = Ker (F_X \to M)$ and $I = Ker ( {F}_S \to L)$. We claim that since the actions in the matched pair of groups
$(M, L, \trid, \fiz)$ are induced by the actions of matched pair of groups $(F_X, {F}_S, \trid, \fiz)$ we have that $$J \subseteq K_A \hbox{ and }I \subseteq N_A$$ where $N_A$ is the kernel of the action of $F_S$ on $ {F}_X$ and $K_A$ is the kernel of the action of ${F}_X$ on $F_S$. 
Indeed for $a = (S^{\pm 1})^k \cap I,x \in X$ using the defining relations we get in $\Lambda$ that $a x = x_0 a_0$ for some $x_0 \in X$ and $a_0 \in(S^{\pm 1})^k$. Projecting to $M \bowtie L$ and using overlining for images we get $\overline{a} \overline{x} = \overline{x_0} \overline{a_0}$. But $\overline{a} = 1$, hence $\overline{a_0} \in M \cap L = 1$ i.e. $a_0 \in I$. Furthermore $\overline{x} = \overline{x_0}$ but by construction the map $X \to \overline{X} = X$ is bijective i.e. $x_0 = x$. Then repeating this we get for $x_0, x_1, \ldots, x_m \in X$ that $a x_0 x_1 \ldots x_m = x_0 a_0 x_1 \ldots x_m = \ldots = x_0 x_1 \ldots x_m a_m$ for some $a_1, \ldots, a_m \in (S^{\pm 1})^k \cap I$. Since this holds for arbitrary $m$ and arbitrary $x_0, \ldots, x_m \in X$ we conclude that $a \in N_A$.

Finally by Theorem \ref{BoKiActions} $G_A = {F}_S/ N_A$ and $G_{\partial A}^{op} = {F_X}/ K_A$.

c) Apply b) for $(M, L, \trid, \fiz)$ substituted by $(M_0, L_0, \trid, \fiz)$. Note that we should substitute $X$ with its image $X_0$ in $M_0$ and $S$ with its image $S_0$ in $L_0$. Then repeating the argument from b) we get that $(M_0, L_0, \trid, \fiz)$ has quotient $( G_{\partial A_0}^{op} , G_{A_0},\trid, \fiz)$ for an automaton $A_0 = (S_0, X_0, r_0)$ where $r_0 : S_0 \times X_0 \to X_0 \times S_0 $ is the projection of $r$ to $S_0 \times R_0$.

d)Note that $N_A$ is the core of $F_S$ in the group $\Lambda = F_X \bowtie F_S$. Recall that core is the intersection of all conjugates of $F_S$ in the group $\Lambda$ i.e. $$N_A = \cap_{g \in \Lambda} gF_Sg^{-1} = \cap_{g \in F_X} gF_Sg^{-1}$$ Similarly $K_A$ is the core of $F_X$ in $\Lambda$ i.e. $$K_A = \cap_{g \in \Lambda}g F_Xg^{-1} = \cap_{g \in F_S} gF_Xg^{-1}$$ Note that
$G_A \simeq {F}_S/ N_A$ and $G_{\partial A}^{op} \simeq {F_X}/ K_A$. Consider $G = G_{\partial A}^{op} \bowtie G_A$. Hence the core of $G_A$ in $G$ is the image of $\cap_{g \in \Lambda} gF_Sg^{-1}$ in $G$, so is trivial. Similarly the core of $G_{\partial A}^{op}$ in $G$ is trivial.
\end{proof}

 We get the immediate corollary

\begin{coro}
\label{exact1}Let $(M, L, \trid, \fiz)$ be a matched pair of groups of finite orbit type.
Let $K_A$ be the kernel of the action of $M$ on $L$ and $N_A$ be the kernel of the action of $L$ on $M$. Then there is a suitable bi-reversible automaton $A$ such that $Ker(M \bowtie L \to G_{\partial A}^{op} \bowtie G_{A} ) = K_A \bowtie N_A \simeq K_A \times N_A $ i.e. there is a short exact sequence of groups
$$1 \to K_A \times N_A \to M \bowtie L \to G_{\partial A}^{op} \bowtie G_A \to 1$$
\end{coro} 
\begin{proof}
Both $K_A$ and $N_A$ are normal in $M \bowtie L$, hence $[K_A, N_A] \subseteq K_A \cap N_A \subseteq M \cap L = 1$.
\end{proof}

Note that $K_A$ is the core of $M$ in $M \bowtie L$ i.e. the biggest normal subgroup of $M \bowtie L$ that is inside $M$. Similarly $N_A$ is the core of $L$ in $M \bowtie L$.

\subsection{Known examples of bi-reversible automaton}
\label{bi-reversibleexample}

Unfortunately we know not much about bi-reversible automaton groups i.e. groups generated by bi-reversible automaton. We can easily define many bi-reversible automata but the difficulty lies in understanding the structure of the group $G_A$. In this section we state some cases when $G_A$ was completely understood and in the following section we state some recent results that explain constrains on the structure of bi-reversible automaton groups. 

1) In \cite{Bo-Ki} Bondarenko and Kivva considered two examples

a) In the first $G_A
= C_3 * C_3$ and $G_{\partial A} = F_2$ is a free group of rank 2. {Here $S = \{ a,b \}$ and $X = \{ x,y \}$.The defining relations (that satisfy the bipartite condition, hence the automaton $A$ is bi-reversible) are 
$$
ax = yb, ay = y^{-1}b, bx = x a^{-1}, by = x^{-1} a
$$}

b) In the second $G_A = F_2 = G_{\partial A}$ is a free group of rank 2.{{Here $S = \{ a,b \}$ and $X = \{ x,y \}$.The defining relations (that satisfy the bipartite condition, hence the automaton $A$ is bi-reversible) are 
$$
ax = x^{-1} b, ay = y^{-1} b^{-1}, bx = y b^{-1}, ay^{-1} = 
x a^{-1}
$$}

\medskip

2) It was shown recently by Francoeur in \cite{Fran} that for any finite abelian group $A_0$ the restricted wreath product $A_0 \wr \mathbb{Z}$ is generated by bi-reversible automaton. Earlier some special cases were considered in \cite{A-Sav}, \cite{B-DA-R}, \cite{Ski-Ste}, \cite{St-Vo-Vo}.

a) The most classic case is the original lamplighter group $C_2 \wr \mathbb{Z}$ studied by Grigorchuk and Zuk in \cite{Gri-Zu}. Here $G_A \simeq C_2 \wr \mathbb{Z} $ with defining relations 
described in \cite{Gri-Zu} that do not satisfy the bipartite condition.
The first bi-reversible automaton for $C_2 \wr \mathbb{Z}$ was constructed only in the final solution 
in \cite{Fran}. Writing down the automaton in \cite{Fran} for this particular group 
it turns out to be the dual of the automaton in \cite{A-Sav} that generates 
$(C_2 \oplus C_2) \wr \mathbb{Z}$.

\medskip

b) The case $G_A \simeq C_3 \wr \mathbb{Z}$ was considered by Bondarenko, D'Angeli and Rodaro em \cite{B-DA-R}. Here $G_{\partial A}^{op}\simeq G_A$

{Here $S = \{ a,b,c \}$ and $X = \{ x_1, x_2, x_3 \}$. The defining relations (that satisfy the bipartite condition, hence the automaton $A$ is bi-reversible) 
$$a x_1 = x_1 a, a x_2 = x_2 b, a x_3 = x_3 c$$
$$ b x_1 = x_3 b, b x_2 = x_1 c, b x_3 = x_2 a$$
$$ c x_1 = x_2 c, c x_2 = x_3 a, c x_3 = x_1 b$$
In \cite{B-DA-R} it is shown that in $G_A$ we have $ab^{-1} = bc^{-1} = ca^{-1}$ and the isomorphism $G_A \simeq C_3 \wr \mathbb{Z}$
sends $a$ to a generator of $\mathbb{Z}$ and $\alpha = ab^{-1}$ to a generator of $C_3$.Then $G_A = M \rtimes Q$ where $Q = \langle a \rangle \simeq \mathbb{Z}$, $M$ is the normal closure of $\alpha$ in $G_A$ and $M$ is abelian group. Note that
$$G_A = \langle a, \alpha = ab^{-1} \ | \ \alpha^3 = 1,[ \alpha^{a^i}, \alpha] = 1 \hbox{ for all } i \in \mathbb{Z} \rangle$$

\medskip
3) In \cite{S-V} Savchuk and Vorobets considered the case when $G_A = C_2 * \ldots * C_2$, $G_{\partial A}$ is not calculated but because of 1a) we believe it is free. {{The goal of \cite{S-V} was to complete the proof of the fact that every finitely generated free group is self-similar.

We write down the defining relations in the case $G_A = C_2 * C_2 * C_2$.
Here $X = \{ x_0, x_1 \}$ and let $S = \{ a,b,c \}$. Then the defining relations (that satisfy the bipartite condition, hence the automaton $A$ is bi-reversible) are
$$ax_0 = x_1 b,\ a x_1 = x_0 b, b x_0 = x_0 a$$ $$bx_1 = x_1c,
cx_0 = x_0c, \ cx_1 = x_1a$$
Here $a,b,c$ correspond to generators of the three copies of $C_2$ in $G_A$.}

\medskip
4) In Rattaggi's calculations no automata are discussed but the results can be translated in this language.
In \cite{Ra1} there is a construction $H_1 = F \bowtie \widetilde{F}$ where both $\widetilde{F}$ and $F$ are free of rank 5 and there is a normal subgroup $\Lambda_1$ in $H_1$ such that $H_1/ \Lambda_1 \simeq (\mathbb{Z}/ 2 \mathbb{Z}) \times (\mathbb{Z}/ 2 \mathbb{Z})$, $\Lambda_1$ is simple, torsion-free. Note here to define $H_1$ we need 10 generators and 25 relations.

\begin{lemma} In the group $H_1$  the kernel of the  action of $\widetilde{F}$ on $F$ is trivial and   the kernel of the   action of $F$ on $\widetilde{F}$ is trivial. In particular 

a) we have a realization of $F_5$ as a self-similar group acting on 10-ary tree.

b) there is a bi-reversible automaton $A$ such that $G_A \simeq F$ and $G_{\partial A}^{op} \simeq \widetilde{F}$.
\end{lemma}

\begin{proof} The kernel $N$ of the action of $\widetilde{F}$ on $F$ is the core
 of $\widetilde{F}$ in $H_1$ i.e. the biggest normal subgroup of $H_1$ that is inside $\widetilde{F}$, hence $N$ is normal in $H_1$. Since $\Lambda_1$ is simple then
$N \cap \Lambda_1 $ is either trivial or $\Lambda_1$. In the latter case $\Lambda_1 \subseteq N \subseteq \widetilde{F}$ but $\Lambda_1$ has finite index in $H_1$ and $\widetilde{F}$ has infinite index in $H_1$, a contradiction. Then $N \cap \Lambda_1 = 1$, hence $N$ embeds in $H_1/ \Lambda_1 \simeq(\mathbb{Z}/ 2 \mathbb{Z}) \times (\mathbb{Z}/ 2 \mathbb{Z})$, so $N$ is a finite group. But $N$ as a subgroup of $\widetilde{F}$ is torsion-free, hence $N = 1$.
Similarly the core of $F$ in $H_1$ is trivial. 
Then we can apply Proposition \ref{Importante} for $M \bowtie L = F \bowtie \widetilde{F}$.
\end{proof}

In \cite{Ra2} there is an example ( example 2.3 in the arxiv version) of a group $H_2 = F \bowtie \widetilde{F}$, so both $F$ and $\widetilde{F}$ are free of rank 3, such that
every normal subgroup of $H_2$ has finite index. Then the proof of the previous lemma applies too and we get

\begin{lemma} In the group $H_2$ the action of $\widetilde{F}$ on $F$ is faithful and the action of $F$ on $\widetilde{F}$ is faithful. In particular 

a) we have a realization of $F_3$ as a self-similar group acting on 6-ary tree.

b) there is a bi-reversible automaton $A$ such that $G_A \simeq F$ and $G_{\partial A}^{op} \simeq \widetilde{F}$.
\end{lemma}

\subsection{Some constrains on the structure of the groups generated by bi-reversible automaton}

 \begin{theorem}\cite{Klim} \label{NonGromov} If a group generated by a bi-reversible Mealy automaton contains an element of infinite order, then it must have exponential growth. \end{theorem} 

 An automaton $M = (S, X, \lambda )$ is reversible if the map $\lambda( -, x)$ is bijective for all $x \in X$.
{{ \begin{theorem}
 \cite{Fran-Mi} \label{Reversible} 
 Let $M$ be a reversible (Mealy) automaton and let $P_M$ be the semigroup generated by $M$. Then, $P_M$ contains a nonabelian free subsemigroup if and
only if $P_M$ contains an element of infinite order.
 \end{theorem}}
Note that every bi-reversible automaton by definition is invertible and reversible.

 \begin{coro}\cite{Fran-Mi}\label{NonGromov2} If G is a group generated by an invertible and reversible (Mealy)
automaton, then G is of exponential growth as soon as it contains an element of
infinite order. In particular, no infinite virtually nilpotent group can be generated
by an invertible and reversible Mealy automaton.
 As a direct consequence, no infinite, finitely generated, virtually nilpotent group can be generated by a reversible Mealy automaton.
\end{coro}

In the following result we generalise the fact that finitely generated nilpotent groups cannot be generated by bi-reversible automaton.
\begin{prop} \label{polyFinal} An infinite polycyclic group cannot be generated by finite bi-reversible automaton. \end{prop}

\begin{proof} By Francoeur \cite[Paragraph after Cor. B]{Fran-preprint} if $G$ is an infinite bi-reversible group
( i.e. an infinite group that is generated by an automaton but note in the classical definition all automata are finite), then there exists a connected, locally finite graph $X$ on which $G$ acts faithfully and geometrically and $Aut(X)$ is not compact-by-discrete. Actually $X$ is the Cayley graph of $G$ with respect to a finite generating set that corresponds to the set of states of the automaton. By \cite{Ma-Sh-St-Wo}*{Proposition3.6}
$Aut(X)$ is not compact-by-discrete is equivalent to $G$ is a virtual uniform lattice in a tdlc (totally discrete locally compact) group $M$, such that $M$ is not compact-by-discrete, hence there is a uniform lattice $G_0$ of $M$ (i.e. $G_0$ is a discrete subgroup of $M$ with compact factor space $G_0/ M$) such that $G_0$ is polycyclic. Using the language of \cite{Boud} $M$ is a tdlc cocompact envelope of the polycyclic group $G_0$. But by \cite{Boud}*{Theorem3.1} any such envelope is compact-by-discrete, a contradiction.
\end{proof}

\section{Criterion for exact factorization of groups via virtual endomorphisms} \label{virt-endo-sec} 

The aim of this section is to link the technique of virtual endomomorphism that enables to construct self-similar groups with exact factorization. In general a group $G$ is transitive self-similar if it acts on a regular tree $X^*$, for $X$ finite, states close and transitively on the first level of the tree $X$.
By \cite{Ne-Si}, \cite{Nekrash} this is equivalent with the existence of a virtual endomorphism $$f : H \to G$$ where $[G: H] = |X|$ that is simple i.e. if $K$ is a normal subgroup of $G$ that is inside $H$ and $f(K) \subseteq K$ then $K = 1$. In general $f$ does 
not need be injective or surjective. The way simple virtual endomorphisms are used they produce a self-similar group but it is never a factor of an exact factorization by the nature of the construction. In this section we make adjustment to this method in order to get an exact factorization, i.e. we get a bi-reversible automaton but unfortunately it could (and most of the times would) be infinite.

 We assume that we have an exact factorization  $F_X \bowtie G$, $F_X$ free, $X = \{ x_1, \ldots, x_s \}$ finite  free  basis and $G$ acts transitively on $X$ and $H$ is the stabiliser of $x_1$ in $G$. The action of $G$ on $X$ is a restriction from the action of $G$ on $F_X$ in the corresponding matched pair of groups $(F_X, G, \trid, \fiz)$. Fix a transversal $$T = \{ t_1, \ldots, t_n \} $$ of $H$ in $G$. All the equalities we write from now on are in   $F_X \bowtie G$.
Define $g_i \in G$ such that
$$ t_i x_1 = x_i g_i \hbox{ for all } 1 \leq i \leq n \hbox{ and } h x_1 = x_1 f(h), g_1 = f(t_1)  \hbox{ for } h \in H$$
This gives a virtual endomorphism $f: H \to G$.
Let $g \in G$, then for $h = t_j^{-1} g t_i \in H$ we have 
$$g x_i g_i = g t_i x_1= t_j ( t_j^{-1} g t_i) x_1 = t_j h x_1 = t_j x_1 f(h) = x_j g_j f( t_j^{-1} g t_i)$$
Thus
\begin{equation} \label{shuva1}  g x_i = x_j g_j f( t_j^{-1} g t_i) g_i^{-1} \hbox{ for }  g t_i \in t_j H  \end{equation} 
Note that the structure of   $F_X \bowtie G$ is completely described by the above equality. Thus we get a structure map
$$r: G\times X \to X \times G $$ 
given by
\begin{equation} \label{virt-end-birever}r(g, x_i) = (x_j, g_j f( t_j^{-1} g t_i)  \hbox{ for  }   g t_i \in t_j H  \end{equation}
In order for the exact factorization of groups $F_X \bowtie G$ to be well defined we need that the maps $$\pi_X r(g, - ): X \to X \hbox{ and }\pi_G r(-, x_i): G \to G$$ to be bijections for all $g \in G$ and all $ 1 \leq i \leq n$ and the map $r$ should be bijective. Note that $\pi_X r(g, - ): X \to X$ is bijective by construction.

\begin{lemma} \label{special} The following  are equivalent

a) $\pi_G r(-, x_i): G \to G$ are bijections for every $i$; $r$ is a bijection; if $r(g, x_i) = (x_j, 1)$ then $i = j, g = 1$;

b) $f$ is injective homomorphism, $[G : H] = n= [G : Im (f)]$, $G = \cup_j g_j Im (f)$ is a disjoint union, $g_1 = f(t_1)$ for $t_1 \in H$.
\end{lemma}

\begin{proof}Suppose b) holds.

Fix $i$ and consider the map $\pi_G r(-, x_i): G \to G$. 
Suppose $ b, g \in G$ such that 
$$b x_i = x_s g_sf(t_s^{-1} b t_i) g_i^{-1}, \ g x_i = x_j g_jf(t_j^{-1} g t_i) g_i^{-1} $$
and $$ g_sf(t_s^{-1} b t_i) g_i^{-1}= g_jf(t_j^{-1} g t_i) g_i^{-1}$$
Then
$$g_j^{-1} g_s = f(t_j^{-1} g t_i)f(t_s^{-1} b t_i)^{-1} =f(t_j^{-1} g b^{-1} t_s)$$

If $G = \cup_j g_j Im (f)$ is a disjoint union then $g_j^{-1} g_s \in Im (f)$ implies that $j = s$ and $ 1 = g_j^{-1} g_s = f(t_j^{-1} g b^{-1} t_s)$. If $f$ is injective then $t_j^{-1} g b^{-1} t_s = 1$, so $g = b$ i.e. the map $\pi_G r(-, x_i): G \to G$ is injective. 

Note that the same argument shows that if $r(g, x_i) = (x_j, 1)$ then $i = j, g = 1$. Indeed if $g_jf(t_j^{-1} g t_i) g_i^{-1}=1$ then $g_i Im(f) = g_j {
 Im (f) }$, hence $i=j$, then $f(t_j^{-1} g t_i) = g_j^{-1} g_i = 1$ and by the injectivity of $f$ we have $1 = t_j^{-1} g t_i = t_i^{-1} g t_i$, so $g = 1$.

If $a \in G$ then 
 $a g_i \in G = \cup_j  g_j Im (f)$, hence  $a g_i \in g_j Im (f)$ for some $j$ and  there is $h \in H$ such that $f(h) = g_j^{-1} a g_i$ and we have for $g = t_j h t_i^{-1}$ 
  that by by (\ref{shuva1}) $ g x_i = x_j g_j f( t_j^{-1} g t_i) g_i^{-1} = x_j g_j f(h) g_i^{-1} = x_j a $. Hence the map $\pi_G r(-, x_i): G \to G$ is surjective. The same argument but fixing $j$ and finding an appropriate $i$ shows that $r$ is surjective.

Finally if $r(g,x_i) = r(c, x_k) $ then
$$g_j f( t_j^{-1} g t_i) g_i^{-1}= g_j f( t_j^{-1} c t_k) g_k^{-1}$$
Then $$f( t_j^{-1} g t_i) g_i^{-1}= f( t_j^{-1} c t_k) g_k^{-1}$$
so $$g_i^{-1} g_k \in Im (f), \hbox{ hence } i = k, f( t_j^{-1} g t_i) = f( t_j^{-1} c t_k)$$
Since $f$ is injective the last implies that $g = c$. Thus $r$ is injective.

 Suppose a ) holds. 

Note that the map $\pi_G r( - , x_1) : G \to G$
restricted to $H$ is the map $f : H \to Im (f)$. Hence $f$ is injective.

Suppose 
 $g_j Im (f) = g_i Im (f)$. Then there is $h \in H$ such that $g_j f(h) g_i^{-1} = 1$.
Then define $g = t_j h t_i^{-1}$ and by (\ref{shuva1})
$r(g, x_i) = 
 (x_j, g_j f( t_j^{-1} g t_i) g_i^{-1})=  (x_j, 1)$. Hence $i=j, g = 1$ and the union $ \cup_i g_i Im(f)$ is disjoint. 

Finally since $\pi_G r(-, x_i): G \to G$ is surjective 
we get that 
\[G = \cup_j g_j Im (f) g_i^{-1},\]
so $G = G g_i = \cup_j g_j Im (f)$ i.e $[G : Im (f)] = n= [G : H]$.
 \end{proof}

We say that the virtual endomorphism $f : H \to G$ is special if 
  $f$ is injective and  $[G : H] = n= [G : Im (f)]$.

\begin{coro}  Let $X$ be a finite set.

a) Suppose that $f$ is a special virtual endomorphism and $r$ is defined by \eqref{virt-end-birever}. Then $r$ induces an exact factorization 
 $F_X \bowtie G$. If we assume further
that $f$ is simple as a virtual endomorphism then the action of $G$ on $F_X$ is faithful. But the  action $F_X$ on $G$ is not necessary faithful.

b) Every exact factorization  $F_X \bowtie G$, where the action of $G$ on $F_X$ is induced by action of $G$ on $X$, is of the type described in a). Furthremore if the action of $G$ on $F_X$ is faithful then $f$ is simple.
\end{coro}

\begin{remark}
In the above theorem we do not know whether $F_X$ acts on $G$ with finite orbits or not, i.e., the action of $G$ on $X^*$ comes from an automaton with finitely many states.
\end{remark}

Now we consider the non-transitive case. We assume that we have an exact factorization 
 $F_X \bowtie G$ that comes from some structure map $r : G \times X \to X \times G$, $F_X$ free, $X = \{ x_1, \ldots, x_s \}$ finite basis and $G$ acts with finitely many orbits on $X$, let $\{ x_1^{(k)} \}_k$ be generators of the orbits and $H_k$ is the stabiliser of $x_1^{(k)}$ in $G$. Fix a transversal $$T^{(k)} = \{ t_1^{(k)}, \ldots, t_{n_k}^{(k)} \} $$ of $H_k$ in $G$ where $ t_1^{(k)} \in  H_k$. All the equalities we write from now on are in  $F_X \bowtie G$.
Define $g_i^{(k)} \in G$ such that
$$ t_i^{(k)} x_1^{(k)} = x_i^{(k)} g_i^{(k)} \hbox{ for all } 1 \leq i \leq  n_k \hbox{ and } h x_1^{(k)} = x_1^{(k)} f_k(h), g_1^{(k)} = f(t_1^{(k)})$$
This gives a virtual endomorphism $f_k: H_k \to G$ .
Let $g \in G$,then repeating the calculations from the transitive case for the orbit generated by $x_1^{(k)}$ we have in   $F_X \bowtie G$
$$g x_i^{(k)} = x_j^{(k)} g_j^{(k)} f_k( (t_j^{(k)})^{-1} g t_i^{(k)}) (g_i^{(k)})^{-1} $$ Thus we get for the structure map
$$r: G\times X \to X \times G $$ 
given by
\begin{equation} \label{virt-end-birever2}r(g, x_i^{(k)}) = (x_j^{(k)}, g_j^{(k)} f_k( (t_j^{(k)})^{-1} g t_i^{(k)}) (g_i^{(k)})^{-1})   \hbox{ for  }   g t_i^{(k)} \in t_j^{(k)} H_k   \end{equation}
In order for the exact factorization of groups $G \bowtie F_X$ to be well defined we need that the maps $$\pi_X r(g, - ): X \to X \hbox{ and }\pi_G r(-,  x_i^{(k)} ): G \to G$$ to be bijective for all $g \in G$ and all $i$ and $k$ and the map $r$ should be bijective. Note that $\pi_X r(g, - ): X \to X$ is bijective by construction. The proof of the following lemma is equal to the proof of Lemma \ref{special}.

\begin{lemma} \label{special2} The following  are equivalent

a) $\pi_G r(-, x_i): G \to G$ are bijections for every $i$; $r$ is a bijection; if $r(g, x_i) = (x_j, 1)$ then $i = j, g = 1$;

b) $f_k$ is an injective homomorphism, $[G : H_k] = n_k= [G : Im (f_k)]$, $G = \cup_j g_j^{(k)} Im (f_k)$ is a disjoint union, $g_1^{(k)} = f_k(t_1^{(k)})$ for $t_1^{(k)} \in H_k$ for all $k$.
\end{lemma}

We say that a set ${\mathcal F} = \{f_1, \ldots, f_s \}$ of virtual endomorphisms $f_k: H_k \to G$ is simple if there is not a non-trivial normal subgroup $K$ of $G$ such that $K \subseteq  \cap_{k} H_k$ such that $K$ is $f_k$ invariant for all   $  k $. The fact that the action of $G$ on $F_X$ is faithful if and only if ${\mathcal F}$ is a simple set of virtual endomorphisms of $G$ is
 \cite{Da-Sa-Si}*{PropositionA}.

\begin{coro} 
a) Suppose that ${\mathcal F} = \{f_1, \ldots, f_s \}$ is a set of special virtual endomorphisms $f_k : H_k \to G$
 and $r$ is defined by \eqref{virt-end-birever2}. Then $r$ induces an exact factorization  $F_X \bowtie G$. If we assume further
that ${\mathcal F}$ is simple system of virtual endomorphisms of $G$ then the action of $G$ on $F_X$ is faithful. But the dual action $F_X$ on $G$ is not necessary faithful.

b) Every exact factorization  $F_X \bowtie G$, where the action of $G$ on $F_X$ is induced by action of $G$ on $X$, is of the type described in a). Furthermore if the action of $G$ on $F_X$ is faithful then $(f_1, \ldots, f_s)$ is simple system.
\end{coro}

\begin{remark}
In the above theorem we do not know whether $F_X$ acts on $G$ with finite orbits or not i.e. that the action of $G$ on $X^*$ comes from an automaton with finitely many states.
\end{remark}

{\begin{coro} Any exact factorization  $L \bowtie G$ of groups where $G$ acts with finite orbits on $L$ is induced by a set of special virtual endomorphisms ${\mathcal F}=\{f_1, \ldots, f_s\}$ where $f_k : H_k \to G$ for $ 1 \leq k \leq s$ and every set of special virtual endomorphisms ${\mathcal F}$ induces an exact factorization  $L \bowtie G$. Furthermore $G$ acts faithfully on $L$ if $ {\mathcal F} $ is a simple set of virtual endomorphisms.
\end{coro}
}
\begin{example}
We already know that $G = \mathbb{F}_p \wr Q$ can be generated by bi-reversible automaton. Here we illustrate the method developed in this section for this group $G$ and assume $p > 2$ an integer number, with $Q = \mathbb{Z} =\langle x \rangle$. Let $A$ be the normal closure of $\mathbb{F}_p$ in $G$ and $a$ a generator of $\mathbb{F}_p$. Then $A \simeq \mathbb{F}_p[x^{\pm 1}]$ with $a$ corresponds to $ 1 \in  \mathbb{F}_p$. Consider $I = (x-1)$ ideal of $A$ and $J = (x+1)$. Then set $H = I \rtimes Q$ and $f : H \to G$ whose restriction on $Q$ is the identity map and $f |_I : I \to J$ given by $f( (x-1) \lambda) = (x+1) \lambda$. Then $f$ is a simple endomorphism. Choose $T =   \{ t_i \ | \ 1 \leq i \leq p \} = \{ g_i \ | \ 1 \leq i \leq p \} $ with $t_i = g_i =  i-1 \in \mathbb{F}_p$ for $ 1 \leq i \leq p$.It suffices to take a generating set of $G$ and show that for each generating element we have only finitely many states. Hence $X^*$ and hence $F_X$ act with finite orbits on $G$.

$G = \langle x, a \rangle$. By definition the set of all states $Q(g) $ of an element $g \in G$ is defined recursively by
$$Q(g) =g \cup (\cup_{i,j} Q( g_j f(t_j^{-1} g t_i) g_i^{-1})$$

First we calculate the states of $a$ on the first level $X$ of $X^*$. Moving to additive notation in $A$ consider $g_j + f( - t_j + a + t_i) - g_i$. Since $a \in \mathbb{F}_p$ then$- t_j + a + t_i = 0_A = 1_G$ then $f(0_A) = 0_A$,then $g_j + f( - t_j + a + t_i) - g_i = g_j - g_i = a$. Then $Q(a) = \{ a \} \cup Q(a)$, so $Q(a) = \{ a \}$.

We calculate now the states of $x$ on the first level $X$ of $X^*$.
Consider $$g_j f(t_j^{-1} x t_i) g_i^{-1} = g_j f(x x^{-1} t_j^{-1} x t_i) g_i^{-1} = g_j x f(t_j^{-x}t_i) g_i^{-1}=$$ $$ g_i x f(t_i^{1-x}) g_i^{-1}= t_i xt_i^{-(x+1)} t_i^{-1} = x t_i^{-1} t_i^{-1} = x  a^{-i+1-i+1}$$
Ent\~ao
$Q(x) = \{ x \} \cup ( \cup_{0 \leq z \leq  p-1}Q(x a^z))$
But $Q(g_1 g_2) \subseteq Q(g_1) Q(g_2)$ so
$$Q(x a^z) \subseteq \cup_{0 \leq z \leq  p-1}Q(x) a^z$$ so 
$Q(x) \subseteq \{ x \} \cup ( \cup_{0 \leq z \leq  p-1} x a^z)$. \end{example}

\vspace{1ex}
\bibliographystyle{abbrv}
\bibliography{refs-inf-ab1.bib}
\end{document}